\documentclass[noams]{compositio}
\usepackage{lineno,hyperref}

\hypersetup{
	colorlinks = true,
	linkcolor = blue,
	anchorcolor = blue,
	citecolor = blue,
	filecolor = blue,
	urlcolor = blue
}
\usepackage{epsfig}  		
\usepackage{epic,eepic}
 \usepackage{color}
 \usepackage[all,arc]{xy}
\usepackage{mathrsfs}
\usepackage[normalem]{ulem}
\usepackage{amsmath,amssymb,enumerate,shellesc}
\usepackage{graphicx}
\usepackage{tikz}
\usetikzlibrary{arrows}
\newtheorem{theorem}{Theorem}[section]
\newtheorem{proposition}[theorem]{Proposition}
\newtheorem{lemma}[theorem]{Lemma}
\newtheorem{corollary}[theorem]{Corollary}

\theoremstyle{definition}

\theoremstyle{remark}

\newtheorem{remark}[theorem]{Remark}

\newcommand{\Q}{\mathbb{Q}}
\newcommand{\C}{\mathbb{C}}

\newcommand{\PP}{\mathbb P}
\newcommand{\OO}{\mathcal O}

\DeclareMathOperator{\ord}{ord}
\DeclareMathOperator{\Aut}{Aut}
\DeclareMathOperator{\divi}{div}

\theoremstyle{remark}

\renewcommand{\contentsname}{Contents\\{\footnotesize\normalfont(A table
of contents should normally not be included)}}
\begin{document}

\title[Unique Range Set]{Optimality and Genericity of Unique Range Sets for entire and meromorphic functions}
\author{Jiaxing Huang}
\email{hjxmath@szu.edu.cn}
\address{School of Mathematical Sciences, Shenzhen University, 518061, P. R. China}
\author{Xiao Yao}
\email{yaoxiao@nankai.edu.cn}
\address{School of Mathematical Sciences, Nankai University, P. R. China}
\thanks{The first author was supported by NSFC of China (No. 12201420 and 12231013) and NSF of Guangdong Province (No. 2026A1515010851), and the second author was supported by NSFC of China (No. 12371074).}

\begin{abstract}
In this paper, we study the genericity problem for unique range sets raised by Shiffman and the conjecture of Khoai on generic unique range sets for meromorphic functions. Using two geometric results stated in the recent work of Guo, Hou and Xie (arXiv:2612.24584), we prove that a Zariski-generic set is a unique range set counting multiplicities if and only if it has at least five points for entire functions and seven points for meromorphic functions. These cardinalities are optimal. 

Moreover, any set of at least four points can be extended to a unique range set for entire functions by adding one point, with only finitely many exceptional choices. The same holds for meromorphic functions if and only if the original set, consisting of at least six points, has trivial Möbius stabilizer. In both cases, the number and algebraic degrees of the exceptional points over the field generated by the original set are uniformly bounded in terms of its cardinality.
\end{abstract}

\maketitle

\section{Introduction and main results}

One of the fundamental results in Nevanlinna theory is the five-value theorem, which asserts that two nonconstant meromorphic functions sharing five distinct values must coincide. A natural question is whether a similar uniqueness theorem holds when the functions share a finite set rather than values. In this setting, the inverse images of the set coincide, but the functions need not take the same value at each point of the common inverse image. This leads to the notion of a unique range set.
Let $S$ be a finite subset of $\mathbb C$, and write
\[
D_S=\sum_{s\in S}[s]
\]
for the corresponding divisor on $\mathbb P^1$.
Two nonconstant meromorphic functions $f,g$ on $\mathbb C$
are said to share $S$ counting multiplicities (CM) if
\[
                         f^*D_S=g^*D_S.
\]
In other words, $f$ and $g$ take values in $S$ at exactly
the same points, with the same total multiplicities, although
the values taken by the two functions need not coincide.
If only the supports of these divisors agree, we say that
$f$ and $g$ share $S$ ignoring multiplicities (IM).

A finite set $S$ is called a unique range set for entire
functions (URSE) or meromorphic functions (URSM) if
sharing $S$ CM forces $f\equiv g$ for every pair of
nonconstant functions in the corresponding class.
Li and Yang \cite{LY} introduced the notion
$$\lambda_E:=\inf\{|S|: S \text{ is a URSE }\}\quad\text{and}\quad \lambda_M:=\inf\{|S|: S \text{ is a URSM }\}$$
where $|S|$ is the cardinality of the set $S$.

The study of unique range sets has its origins in the functional equation $h\circ f=h\circ g$, where $h$ is a given meromorphic function on $\C$. A classical problem is to characterize those functions $h$ for which this equation implies $f=g$ (see \cite[Chapter~8]{Gross72}). A related problem is to characterize polynomials
$h$ for which $h(f)=ch(g)$, with $c\in\C^*$,
forces $f\equiv g$.
For entire functions, a complete characterization
was obtained by Pakovich \cite[Theorem~C]{Pak10}.
If $S$ is the zero set of $h$, then the identity $h\circ f=h\circ g$ implies that $f$ and $g$ share $S$ IM. In 1982, Gross and Yang \cite{GY82} showed that the zero set of $h(z)=e^z+z$ is a URSE, providing an example of a unique range set with infinite cardinality. Since then, much attention has been devoted to finding finite unique range sets of minimal cardinality for entire and meromorphic functions.
 These results led to the
classical bounds
\[
                 5\leq\lambda_E\leq7,
       \qquad   6\leq\lambda_M\leq11.
\]
See  e.g., \cite{LY,Yi,FR} and \cite[pp.~144--145, 155]{MS} for an account of the
classical results and related questions.

There are two natural questions left by these bounds.
The first is to determine the exact values of
$\lambda_E$ and $\lambda_M$. In particular, can six points
ever determine a meromorphic function? The second is
whether uniqueness is a phenomenon confined to specially
constructed sets or is instead typical among finite subsets
of $\mathbb C$.

The second question has a particularly interesting history.
Shiffman \cite{Shi} studied uniqueness sets and uniqueness
polynomials and raised the problem of generic uniqueness
for finite sets of sufficiently large cardinality.
A property of an $n$-point set is said to be
\emph{Zariski-generic} if it holds on a nonempty
Zariski-open subset of the configuration space
\[
T_n=\{(s_1,\ldots,s_n)\in\mathbb C^n:
                         s_i\ne s_j\text{ for }i\ne j\}.
\]
 In a related direction,
Khoai \cite{Khoai} connected unique range sets with
hyperbolic surfaces and proposed a genericity conjecture
for meromorphic functions: a generic set of at least seven
points should be a URSM. He also suggested that the optimal
meromorphic cardinality should be $7$.

We shall relate these questions to the following two
special cases of
\cite[Theorem~1.1 and Lemma~2.3]{GHX}, concerning the geometry of surfaces of
general type.

For an irreducible projective curve $C$, let
$\widetilde C$ denote its normalization and $g(C)$
its geometric genus, namely, the genus of
$\widetilde C$.

\medskip
\noindent
{\rm (G)} {\it Every entire curve on a smooth projective
surface of general type is algebraically degenerate.}

\medskip
\noindent
{\rm (U)} {\it Let $\{X_t\}_{t\in T}$ be a smooth projective
family of irreducible surfaces of general type
in $\PP^3$, parametrized by an irreducible
complex algebraic variety $T$.
Then there exist a nonempty Zariski-open subset
$U\subset T$ and a positive integer $D$ such that
every irreducible algebraic curve $C\subset X_t$
of $g(C)\le 1$ satisfies
\[
\deg C\leq D
\]
for every $t\in U$.
}

\medskip
\begin{remark}
Both {\rm (G)} and {\rm (U)} are asserted in the
recent AI-assisted work \cite{GHX}. As the proofs
have yet to be fully verified, we formulate our
main results conditionally on these statements.
\end{remark}
The purpose of this paper is to settle the above
questions under {\rm (G)} and {\rm (U)}. 
More precisely,
under {\rm (G)}, we determine the optimal cardinalities
of unique range sets for entire and meromorphic
functions. Assuming additionally {\rm (U)}, we prove that
a Zariski-generic set of $n$ points is a URSE
if and only if $n\geq5$, and a URSM if and only
if $n\geq7$.

\medskip
\noindent\textbf{The main results.}
Our first result determines the minimal cardinalities.

\begin{theorem}\label{sharp}
 Under {\rm (G)}, $\lambda_E=5$ and $\lambda_M=7$.
\end{theorem}

The lower bounds $\lambda_E\geq5$ and $\lambda_M\geq7$
are already known and follow from explicit constructions.
Here we prove that for any two disjoint triples
$U,V\subset\mathbb P^1$, there exist distinct nonconstant
meromorphic functions sharing $U$ and $V$ separately CM.
This rules out every six-point URSM.

The upper bounds are obtained from a rigidity theorem for
algebraically dependent functions. Under {\rm (G)}, this
theorem also yields explicit examples attaining the two
minimal cardinalities. Namely, if $e$ denotes the base of
the natural logarithm, then
\[
S_E=\{0,1,2,3,e\},\qquad
S_M=\{0,1,2,3,4,6,e\}
\]
are respectively a URSE and a URSM.

Our second result concerns the following Zariski-generic situation.

\begin{theorem}[Zariski-generic unique range sets]
\label{generic}
The following statements hold.
\begin{itemize}
\item[(1)] No set of cardinality at most four is a URSE.
\item[(2)] No set of cardinality at most six is a URSM.
\end{itemize}
Moreover, under {\rm (G)} and {\rm (U)}, the following hold.
\begin{itemize}
\item[(3)] A Zariski-generic set of $n$ points is a URSE
if and only if $n\geq5$.
\item[(4)] A Zariski-generic set of $n$ points is a URSM
if and only if $n\geq7$.
\end{itemize}
\end{theorem}

The key ingredient in the proofs of our main results
is the following uniqueness theorem for algebraically
dependent functions, which is independent of {\rm (G)}
and {\rm (U)}. It establishes uniqueness in the entire
case and characterizes all possible pairs of distinct
functions in the meromorphic case, provided that the
shared set contains a marked point.

For a finite set $A\subset\mathbb C$, let
\[
\operatorname{Aut}(A)
=\{M\in\operatorname{PGL}_2(\mathbb C):M(A)=A\}
\]
be its M\"obius stabilizer. We call $a$ a marked point of
$S=A\cup\{a\}$ if $a$ is transcendental over $\mathbb Q(A)$.

\begin{theorem}
\label{marked}
Suppose $S=A\cup\{a\}$ has a marked point $a$, and let
$f,g$ be nonconstant, algebraically dependent meromorphic
functions sharing $S$ IM.
\begin{enumerate}
\item If $|S|\geq5$ and both $f$ and $g$ are entire,
then $f\equiv g$.

\item If $|S|\geq7$ and $f\not\equiv g$, then
$g=M\circ f$ for some nonidentity
$M\in\operatorname{Aut}(A)$, and $f$ omits both
$a$ and $M^{-1}(a)$.
\end{enumerate}
\end{theorem}
In particular, under {\rm (G)}, a marked set
$S=A\cup\{a\}$ with $|S|\geq7$ is a URSM if and only if
$\operatorname{Aut}(A)$ is trivial.
\begin{remark}
Theorem~\ref{marked} is independent of both
\textup{(G)} and \textup{(U)} and requires only
IM sharing. It provides an unconditional reduction
of the uniqueness problem for marked sets to the
study of algebraic dependence.

Indeed, let $S=A\cup\{a\}$ be a marked set.
If $|S|\geq5$ in the entire case, or if $|S|\geq7$
and $\Aut(A)$ is trivial in the meromorphic case,
then any counterexample to uniqueness would
necessarily consist of two algebraically independent
functions.

As we shall see in Section \ref{sec:surface}, in the case of CM
sharing, such a pair would give rise to a Zariski
dense entire curve on a smooth projective surface
of general type. This observation connects the
genericity problems of Shiffman and Khoai with
the Green--Griffiths--Lang conjecture.
\end{remark}

Combining Theorem~\ref{marked} with {\rm (G)} and
{\rm (U)}, we obtain a quantitative refinement of
Theorem~\ref{generic}. More precisely, we fix $n-1$
points arbitrarily and establish uniform bounds for
the number and algebraic degrees of the exceptional
choices of the remaining point.

\begin{theorem}
\label{exceptional}
Assume {\rm (G)} and {\rm (U)}. For every
$n\geq5$, there exists a positive integer $N(n)$
such that, for every set $A\subset\mathbb C$ with
$|A|=n-1$, the following statements hold.
\begin{enumerate}
\item There are at most $N(n)$ points
$a\in\mathbb C\setminus A$ for which
$A\cup\{a\}$ is not a URSE.

\item Suppose $n\geq7$. If $\operatorname{Aut}(A)$
is trivial, there are at most $N(n)$ points
$a\in\mathbb C\setminus A$ for which
$A\cup\{a\}$ is not a URSM. Otherwise,
$A\cup\{a\}$ is not a URSM for any
$a\in\mathbb C\setminus A$.
\end{enumerate}
Moreover, whenever the exceptional set is finite,
every exceptional point $a$ is algebraic over
$\mathbb Q(A)$ of degree at most $N(n)$.
\end{theorem}

\medskip
\noindent\textbf{Strategy of proof.}
The first step is to establish the algebraic dependence
of two meromorphic functions sharing a finite set
$S=\{s_1,\ldots,s_n\}$ CM. To this end, we associate
to $S$ the binary form
\[
F(U,V)=\prod_{s\in S}(U-sV)
\]
and the projective surface
\[
X_S=\{F(X_0,X_1)=F(X_2,X_3)\}
\subset\mathbb P^3.
\]
For $n\geq5$, this is a smooth surface of general type,
since
$K_{X_S}\simeq\mathcal O_{X_S}(n-4)$.
A pair of meromorphic functions sharing $S$ CM lifts
to an entire curve in $X_S$. Under {\rm (G)}, the
lifted curve is algebraically degenerate, and hence
the two functions are algebraically dependent.

The key step is to establish a uniqueness theorem for
algebraically dependent functions. We consider the
normalization of the algebraic curve defined by the
relation between the two functions. The uniformization
theorem restricts its genus and the number of omitted
points. By extending a derivation of $\mathbb C$ that
fixes the unmarked values and moves the marked point,
we construct a rational differential on the normalization.
An estimate for the degrees of its zero and pole divisors
forces this differential to vanish. This leads to
uniqueness in the entire case and a precise description
of the possible pairs of distinct functions in the
meromorphic case.

Finally, {\rm (U)} allows us to obtain a uniform degree
bound for the algebraic curves containing the lifted
images as $S$ varies. This enables us to describe the
exceptional configurations by finite-dimensional
algebraic data and to prove that the corresponding
exceptional loci are constructible over $\mathbb Q$.
Combining this with Theorem~\ref{marked}, we establish
Zariski-genericity and obtain uniform bounds for both
the number and the algebraic degrees of the exceptional
points.

The paper is organized as follows.
Section \ref{sec:surface} establishes the lower bounds and the algebraic
dependence of functions sharing a finite set CM.
Section \ref{sec:marked} proves Theorem~\ref{marked}.
Section \ref{opt} determines the optimal cardinalities and
presents some further consequences of Theorem~\ref{marked}.
Section \ref{sec:zariski} establishes Zariski-genericity and uniform
bounds for exceptional points.

\medskip
\noindent\textbf{Acknowledgements.}
The first author would like to express his gratitude
to his PhD supervisor, Professor T. W. Ng, for
introducing him to the study of unique range sets
and suggesting the problem considered in this paper
during his doctoral studies.

\medskip
\noindent\textbf{Use of generative AI.} The first author had long considered establishing
algebraic dependence between functions sharing a
finite set from the perspective of complex geometry.
The recent work of Guo, Hou and Xie \cite{GHX}
motivates us to pursue this idea further.
However, passing from algebraic dependence to
uniqueness remains a substantial difficulty. Our initial attempts using Nevanlinna theory and jet differentials did not yield the desired rigidity of the underlying algebraic correspondence. During our interaction with ChatGPT Astra 6.3, it suggested revisiting the problem from the perspective of the Riemann–Hurwitz formula, replacing the integrated estimates of Nevanlinna theory by exact divisor estimates on compact Riemann surfaces. It subsequently developed the key rigidity argument based on differentiation with respect to a marked point, thereby bridging the gap between algebraic dependence and uniqueness.

ChatGPT Astra 6.3 also developed an alternative,
largely analytic approach towards an unconditional
proof of Theorem~\ref{sharp}, independent of the geometric
results in \cite{GHX}. This approach involves,
among other techniques, jet differentials, parameter
variation, and approximately holomorphic normal
variations. At present, the authors have not yet
fully understood and verified certain parts of
this argument. We have therefore chosen to present
the geometric approach in this paper, owing to its
conceptual simplicity and its unified treatment of
entire and meromorphic functions. We may present
the alternative analytic approach in a subsequent
paper, subject to a complete verification of the
argument.

Generative AI was further used in revising the manuscript, polishing the exposition, refining proofs, and elaborating technical arguments in the Appendix. All proofs presented in this paper have been carefully checked by the authors, who take full responsibility for their correctness.

\section{Lower bounds and algebraic dependence}
\label{sec:surface}
The lower bound $\lambda_E\ge5$ is classical.
A question explicitly raised by Khoai \cite{Khoai}
is whether every six-point set fails to be a URSM.
We answer this question affirmatively by proving
the following stronger assertion.
\begin{proposition}\label{six}
For any two disjoint triples $U,V\subset\PP^1$, there exist
distinct nonconstant meromorphic functions sharing $U$ and
$V$ separately CM.
\end{proposition}

\begin{proof}
Let
$U:=\{u_1, u_2, u_3\}$ and $V:=\{v_1, v_2, v_3\}$ be two disjoint sets with distinct elements.
Consider the divisors
\[
D_U=\sum_{u\in U}[u],
\qquad
D_V=\sum_{v\in V}[v].
\]
After a M\"obius change of coordinates, we may
assume that $U\cup V\subset\C$.
We define the rational function 
$$R(z):=c\prod_{i=1}^3\frac{z-u_i}{z-v_i},$$
then
\[
(R)_0=D_U,\qquad (R)_\infty=D_V.
\]

Consider the algebraic curve
\[
C=\{(X,Y)\in\PP^1\times\PP^1:R(X)=R(Y)\}
\]
and the diagonal
\[
\Delta=\{(X,Y)\in\PP^1\times\PP^1:X=Y\}.
\]
Since $R$ is nonconstant, $\Delta$ occurs in $C$
with multiplicity one. Thus the residual divisor
\[
C':=C-\Delta
\]
is an effective divisor of bidegree $(2,2)$
and does not contain $\Delta$ as an irreducible
component.
Clearly, the divisor $C'$ has no horizontal or vertical components.
Otherwise, a component of the form
$\{x_0\}\times\PP^1$ or $\PP^1\times\{y_0\}$ would imply
$R$ is constant, which is a contradiction.

Now, take an irreducible component $\Gamma$ of $C'$ with bidegree $(i,j)$. Since $C'$ has bidegree $(2,2)$ and contains no horizontal
or vertical components, we have
\[
1\leq i,j\leq2.
\]

Let $\widetilde{\Gamma}$ denote the normalization of
$\Gamma$. By the adjunction formula on
$\PP^1\times\PP^1$, the arithmetic genus of a curve of
bidegree $(i,j)$ is
\[
p_a(\Gamma)=(i-1)(j-1),
\]
and then, the geometric genus satisfies
\[
g(\widetilde{\Gamma})
\leq p_a(\Gamma)
=(i-1)(j-1)\leq1.
\]
Since $g(\widetilde{\Gamma})\leq1$, the
uniformization theorem yields a nonconstant
holomorphic map
$h:\C\longrightarrow\widetilde{\Gamma}.$
Let
\[
\tau:\widetilde{\Gamma}\longrightarrow\Gamma
\]
be the normalization map, and let
\[
\pi_1,\pi_2:\PP^1\times\PP^1\longrightarrow\PP^1
\]
be the two coordinate projections. Define
\[
f=\pi_1\circ\tau\circ h,
\qquad
g=\pi_2\circ\tau\circ h.
\]
Both are nonconstant. Otherwise, the corresponding
projection would be constant on $\Gamma$, making $\Gamma$
a vertical or horizontal component, contrary to the
construction.

Furthermore, $f$ and $g$ are distinct. If $f\equiv g$,
then $$\tau(h(\mathbb C))\subset\Gamma\cap\Delta.$$ Since $h$ is nonconstant, its image is open in
$\widetilde{\Gamma}$, and hence
$\Gamma\subset\Delta$, contradicting the fact that $\Delta$ is not an
irreducible component of $C'$, since $\Delta$
occurs in $C$ with multiplicity one.

By construction, $\tau(h(\mathbb C))\subset\Gamma\subset C$.
Therefore
\[
R\circ f\equiv R\circ g.
\]
Consequently, we have
\[
f^*D_U=g^*D_U,
\qquad
f^*D_V=g^*D_V,
\]
as divisors on $\mathbb C$, as $$(R\circ f)_0=f^*((R)_0)=(R\circ g)_0=g^*((R)_0)$$ and $$(R\circ f)_\infty=f^*((R)_\infty)=(R\circ g)_\infty=g^*((R)_\infty).$$ Thus $f$ and $g$ share $U$ and $V$
separately CM, as required.
\end{proof}

\begin{corollary}\label{lower}
\(
\lambda_E\geq5\)
and \(\lambda_M\geq7.
\)
\end{corollary}

\begin{proof}
As $5\le\lambda_E\le7$ and $6\le\lambda_M\le11$, it suffices to show that $\lambda_M\ne 6$.
This can be done by using Proposition \ref{six}.

\end{proof}

\begin{proposition}\label{lift}
Assume (G). Let $S$ be a finite set of $\C$ with $|S|\ge 5$. Then any two meromorphic functions sharing $S$ CM are algebraically dependent over $\C$.
\end{proposition}

\begin{proof}
Let $f$ and $g$ be two meromorphic functions sharing $S$ CM.
If either function is constant, the assertion is
immediate. We may therefore assume that both $f$ and $g$
are nonconstant.

The proof is similar to the argument of \cite[Theorem 2.1]{Khoai}.

Let
\[
f=\frac{f_0}{f_1},
\qquad
g=\frac{g_0}{g_1},
\] be nonconstant meromorphic functions,
where $f_0,f_1,g_0,g_1$ are entire functions and neither
pair $(f_0,f_1)$ nor $(g_0,g_1)$ has a common zero.

Define
\[
F(U,V):=\prod_{s\in S}(U-sV).
\]
Then $F$ is a homogeneous polynomial of degree $n\ge 5$.
Its zero divisor on $\PP^1$ is precisely $D_S$.
Consider the surface
\[
X_S=
\bigl\{
[X_0:X_1:X_2:X_3]\in\PP^3:
F(X_0,X_1)=F(X_2,X_3)
\bigr\}.
\]
Since $F$ has only simple zeros on $\PP^1$, the surface
$X_S$ is smooth and hence irreducible (see Appendix).
By the adjunction formula, the canonical bundle
\[
K_{X_S}=
\bigl(K_{\PP^3}\otimes
\mathcal O_{\PP^3}(n)\bigr)\big|_{X_S}\cong\mathcal O_{X_S}(n-4)
\]
is ample and hence $X_S$ is of general type.

Since $f$ and $g$ share $S$ CM, there exists an entire function $h$ such that
\[
\frac{F(f_0,f_1)}{F(g_0,g_1)}=e^h=(e^{h/n})^n,
\]
and then
\[
F(e^{h/n}g_0,e^{h/n}g_1)
=(e^{h/n})^nF(g_0,g_1)
=F(f_0,f_1).
\]
It follows that
\[
\Phi=
[f_0:f_1:e^{h/n}g_0:e^{h/n}g_1]:
\C\longrightarrow\PP^3
\]
is a holomorphic map whose image is contained in $X_S$ (one can also see the proof of \cite[Theorem 2.1]{Khoai}).
By {\rm (G)} or \cite[Theorem~1.1]{GHX}, the image $\Phi(\C)$ is contained in an algebraic curve $C\subsetneq X_S$.
 Hence $f$
and $g$ are algebraically dependent over $\C$.
\end{proof}

\begin{remark}[A uniform relation]
In fact, the full finiteness assertion in \cite[Theorem~1.1]{GHX} yields a stronger conclusion for a fixed set $S$, that is,  
for $|S|\ge 5$, there
is a single nonzero $Q_S\in\C[X,Y]$ such that $Q_S(f,g)=0$ for
every meromorphic pair $(f, g)$ sharing $S$ CM. 

\end{remark}

\begin{remark}
Algebraic dependence alone does not imply uniqueness.
Indeed, let $S$ be the set of $n$th roots of unity and
let $\omega\ne1$ be an $n$th root of unity. For any
nonconstant meromorphic function $f$, the functions
$f$ and $\omega f$ are algebraically dependent and
share $S$ CM, yet they are distinct.
\end{remark}

\section{Rigidity of algebraic correspondences}
\label{sec:marked}

Let $f$ and $g$ be nonconstant and algebraically dependent. Consider
the map
\[
F=(f,g)\colon\mathbb C\longrightarrow\mathbb P^1\times\mathbb P^1.
\]
The Zariski closure of $F(\mathbb C)$ is an algebraic curve.
Let $C$ be its smooth projective normalization, and let
$x,y\colon C\to\mathbb P^1$ be the two coordinate projections.
Then $F$ lifts to a nonconstant holomorphic map
$\phi\colon\mathbb C\to C$ such that
\[
f=x\circ\phi,\qquad g=y\circ\phi.
\]
In particular, $\mathbb C(C)=\mathbb C(x,y)$. Write
$B=C\setminus\phi(\mathbb C)$.
By uniformization and Picard's theorem,
\begin{equation*}
           g(C)\le1,\qquad |B|\le2-2g(C).
\end{equation*}
Moreover, if both $f$ and $g$ are entire, then $g(C)=0$ and $|B|\le 2$. Since $f=x\circ\phi$
and $g=y\circ\phi$ have no poles, all poles of $x$ and $y$
must belong to $B$. If $g(C)=1$, then $B=\emptyset$, so $x$ and $y$ are holomorphic functions
on the compact Riemann surface $C$, hence constant, a
contradiction. 

Finally, suppose that $f$ and $g$ share a set $S$ IM. Then
\[
f(z)\in S\quad\Longleftrightarrow\quad g(z)\in S
\qquad(z\in\mathbb C).
\]
Since $\phi(\mathbb C)=C\setminus B$, it follows from
$f=x\circ\phi$ and $g=y\circ\phi$ that
\begin{equation}\label{support}
          x(P)\in S\ \Longleftrightarrow\ y(P)\in S
                       \qquad(P\in C\setminus B).
\end{equation}
For convenience, we say that the coordinates $x$ and $y$ share $S$
on $C\setminus B$ if \eqref{support} holds.

\subsection{A differential attached to the marked point}
Let $S=A\cup\{a\}$ be as in Theorem~\ref{marked}. Since
$a$ is transcendental over $\mathbb Q(A)$, we may include
$a$ in a transcendence basis $\mathcal T$ of $\mathbb C$
over $\mathbb Q(A)$. Define a derivation $\delta$ on the field
$\mathbb Q(A)(\mathcal T)$ by
\[
\delta(a)=1,\qquad
\delta(t)=0\quad(t\in\mathcal T\setminus\{a\}).
\]
Since $\mathbb C$ is algebraic over
$\mathbb Q(A)(\mathcal T)$, $\delta$ extends uniquely to
a derivation of $\mathbb C$ by the extension
theorem for derivations over separable algebraic
extensions (see \cite[Chapter~VIII, \S5, Theorem~5.1]{Lang2002}).
In particular,
\[
\delta|_{\mathbb Q(A)}=0,\qquad \delta(a)=1.
\]

 Choose a nonconstant local parameter
$t\in \mathbb C(C)$ at a point $P\in C$. First extend $\delta$ to
$\mathbb C(t)$ by setting $D(t)=0$. Since
$\mathbb C(C)/\mathbb C(t)$ is finite and separable, this derivation
extends uniquely to $\mathbb C(C)$ by the same extension theorem. We thus obtain
an extension $D\colon \mathbb C(C)\to \mathbb C(C)$ of $\delta$ satisfying
$D(t)=0$.
Define the rational differential
\begin{equation*}
\omega=
\begin{vmatrix}
Dx&Dy\\
dx&dy
\end{vmatrix}
=(Dx)\,dy-(Dy)\,dx,
\end{equation*}
where $dx,dy$ are the differentials over $\mathbb C$. This differential is independent of the choice of the extension $D$, as
the difference $V$ of two extensions is a derivation of
$\mathbb C(C)$ vanishing on $\mathbb C$. Since $C$ is a curve, the
differentials $dx$ and $dy$ are linearly dependent over
$\mathbb C(C)$, and hence
\[
                         (Vx)\,dy-(Vy)\,dx=0,
\] which proves the asserted independence.

We next record a local property of $D$. Under the
Laurent expansion embedding
$\mathbb C(C)\hookrightarrow\mathbb C((t))$, the extension
satisfying $D(t)=0$ acts by
\[
D\left(\sum_{j\ge j_0}c_jt^j\right)
=\sum_{j\ge j_0}\delta(c_j)t^j.
\]
Indeed, this follows from Leibniz's rule and the
uniqueness of the extension to the finite separable
extension $\mathbb C(C)/\mathbb C(t)$.

Consequently, if $s\in\ker\delta$ and
$\ord_P(x-s)=m>0$, then
\begin{equation*}
\ord_P(Dx)\ge m.
\end{equation*}
On the other hand, if $x(P)=a$, then
\begin{equation*}
Dx(P)=\delta(a)=1.
\end{equation*}

\begin{lemma}\label{omega}
Assume the coordinates $x$ and $y$ share $S$ on $C\setminus B$.
Then, 
$$\omega\equiv 0$$ if $n\ge7$, or if $n\ge5$
and $f,g$ are entire.
\end{lemma}

\begin{proof}
Interchanging $x,y$ if necessary, assume that
$d=\deg x\ge h=\deg y$. Suppose that $\omega\not\equiv0$.

We first establish local estimates over the fibres of $x$
above $A$. Let $P\in C$ satisfy $x(P)=s\in A$, and let
$m=\ord_P(x-s)$. Choosing a local parameter $t$ with
$D(t)=0$, we may write
\[
x=s+\sum_{j\ge m}c_jt^j,\qquad c_m\ne0.
\]
Since $\delta(s)=0$, we have
\[
Dx=O(t^m),\qquad
dx=O(t^{m-1})\,dt.
\]

If $P\notin B$, then \eqref{support}
gives either $y(P)\in A$ or $y(P)=a$. In the first
case, setting $q=\ord_P(y-y(P))\ge1$, we obtain
\[
Dy=O(t^q),\qquad dy=O(t^{q-1})\,dt,
\]
and hence
\begin{equation}\label{omega-AB}
\ord_P\omega\ge m+q-1\ge m.
\end{equation}
In the second case, $Dy(P)=1$, so that
\[
Dy=1+O(t),\qquad dy=O(1)\,dt.
\]
Consequently,
\begin{equation}\label{omega-aB}
\ord_P\omega\ge m-1.
\end{equation}

If $P\in B$, let $\beta$ be the pole order of $y$ at
$P$, taking $\beta=0$ if $y$ is regular there. The
local Laurent expansion gives
\[
Dy=O(t^{-\beta}),\qquad
dy=O(t^{-\beta-1})\,dt.
\]
Together with the estimates for $Dx$ and $dx$, this yields
\begin{equation}\label{omega-B}
\ord_P\omega\ge m-\beta-1.
\end{equation}

\noindent\textbf{Case 1: Meromorphic functions.} At a
point $P$ where $x,y$ have pole orders $\alpha,\beta$,
respectively (allowing zero for a regular function), the
local Laurent expansion gives
\[
Dx=O(t^{-\alpha}),\qquad
Dy=O(t^{-\beta}),
\]
and hence
\begin{equation}\label{omega-pole}
\ord_P\omega\ge-\alpha-\beta-1.
\end{equation}
At a pole $P$ of either $x$ or $y$, we have
$\alpha+\beta\ge1$, and hence
\[
\ord_P\omega+2\alpha+2\beta
\ge\alpha+\beta-1\ge0.
\]
At points where both $x$ and $y$ are regular,
$\omega$ is also regular. Thus the divisor
\[
Z:=\divi(\omega)+2(x)_\infty+2(y)_\infty
\]
is effective. By the fact that the divisor of any nonzero meromorphic differential on $C$ has degree $2g(C)-2$, we have
$$\deg Z=2g(C)-2+2d+2h.$$

Now, by (\ref{omega-AB})-(\ref{omega-B}), for every $P\in x^{-1}(s)$, $s\in A$, we have
\[
\ord_P(Z)\ge
\begin{cases}
\ord_P(x-s)-1,& P\in B,\\
\ord_P(x-s)-1,& P\notin B,\ y(P)=a,\\
\ord_P(x-s),& P\notin B,\ y(P)\in A.
\end{cases}
\]

Now
\[
\sum_{s\in A}\sum_{P\in x^{-1}(s)}\ord_P(x-s)
=|A|d=(|S|-1)d.
\]
The first exceptional case involves at most $|B|$ points,
while the second involves at most $h$ points, since
$$E:=\{P\in C\setminus B: x(P)\in A,\ y(P)=a\}\subset y^{-1}(a),$$ it follows that 
$$|E|\le\deg y=h.$$
Consequently,
\[
\sum_{s\in A}\sum_{P\in x^{-1}(s)}
\ord_P(Z)
\ge (|S|-1)d-|B|-h.
\]
Hence
\[
(|S|-1)d-h-|B|
\le \deg Z
=2g(C)-2+2d+2h.
\]
Using $|B|\le 2-2g(C)$, we obtain
\[
(|S|-3)d\le 3h.
\]
This is impossible for $|S|\ge7$, since $d\ge h$.

\medskip
\noindent\textbf{Case 2: Entire functions.} Since $f,g$ are entire, the polar divisors
$(x)_\infty$ and $(y)_\infty$ are supported on $B$.
Consider the divisor
\[
Z'=\divi(\omega)+(x)_\infty+(y)_\infty
+\sum_{P\in B}[P]
\]
At a
point $P$ where $x,y$ have pole orders $\alpha,\beta$,
respectively, by \eqref{omega-pole}, we have 
$\ord_PZ'=\ord_P\omega+\alpha+\beta+1\ge 0.$
At points where both functions are regular, $\omega$
is also regular. Thus $Z'$ is effective, and 
$$\deg Z'=2g(C)-2+d+h+|B|.$$
Moreover, at a point $P\in B$ with $x(P)=s\in A$,
we have $\alpha=0$, and \eqref{omega-B} gives
\[
\ord_P Z'\ge m-\beta-1+\beta+1=m.
\]
Combining this with \eqref{omega-AB} and
\eqref{omega-aB}, we see that
$\ord_P Z'\ge m$ at every point $P\in x^{-1}(s)$,
$s\in A$, except possibly at points outside $B$
where $y(P)=a$, at which $\ord_P Z'\ge m-1$.
Since there are at most $h$ such exceptional points, summing
over the fibres $x^{-1}(s)$, $s\in A$, yields
\[
(|S|-1)d-h\le\deg Z'=2g(C)-2+d+h+|B|.
\]
By $|B|\le 2-2g(C)$, we have
\[
(|S|-2)d\le2h,
\]
which is impossible for $|S|\ge5$, again because
$d\ge h$.

\end{proof}

\subsection{Proof of Theorem~\ref{marked}}
Let $Q\in\mathbb C[X,Y]$ be an irreducible polynomial
satisfying $Q(x,y)=0$, normalized so that one of its
nonzero coefficients is $1$.
Applying $D$ and the differential $d$ over $\mathbb C$
to $Q(x,y)=0$, respectively, we obtain
$$Q^\delta(x,y)+Q_X(x,y)Dx+Q_Y(x,y)Dy=0$$
and 
$$Q_X(x,y)\,dx+Q_Y(x,y)\,dy=0.$$
where $Q^\delta$ is obtained by applying $\delta$ to
the coefficients of $Q$. By Lemma~\ref{omega},  we get
\[
Q^\delta(x,y)\,dx
=Q_Y(x,y)\big((Dx)\,dy-(Dy)\,dx\big)
=Q_Y(x,y)\omega=0.
\]
Hence
$$Q^\delta(x,y)=0.$$
By the irreducibility of $Q$ and $\deg Q^\delta\le\deg Q$,
we have $Q^\delta=cQ$ for some $c\in\mathbb C$.
Since $1$ is a coefficient of $Q$ and $\delta(1)=0$, 
it follows that $c=0$, and hence $$Q^\delta=0.$$
It follows that $Q\in K[X, Y]$ with  $K=\ker\delta$ and $a$ is transcendental
over $K$.

Suppose now that $f\not\equiv g$.
We claim that if $P\in C$ satisfies $x(P)=a$,
then $y(P)\notin K\cup\{a,\infty\}$.
Indeed, if $y(P)\in K$, then, $a$ is algebraic over $K$ by $Q(x, y)=0$, a contradiction. Also, $y(P)\ne\infty$,
since the leading coefficient of $Q$ in $Y$ is
a nonzero polynomial over $K$ and hence does not
vanish at $a$. Finally, $y(P)\ne a$, since
$Q(a,a)=0$ would imply $Q(X,X)\equiv0$, forcing
the curve to be the diagonal.

Since $A\subset K$, the claim shows that
$y(P)\notin S$.
Thus, $x(P)\in S$ but $y(P)\notin S$. By
\eqref{support}, we must have $P\in B$. Hence
\(
x^{-1}(a)\subset B.
\)
By symmetry, $y^{-1}(a)\subset B$ as well.
Consequently,
\begin{equation}\label{disjoint}
x^{-1}(a)\sqcup y^{-1}(a)\subseteq B.
\end{equation}

The discriminant of $Q$ in $Y$ is a nonzero polynomial over $K$ by
separability, so it does not vanish at $a$. Thus $Q(a,Y)$ has
$\deg_Y Q=\deg x=d$ distinct roots. Each of its $d$ distinct roots gives a
distinct smooth point of the curve. Consequently,
$|x^{-1}(a)|=d.$
By symmetry, $|y^{-1}(a)|=h$.
Hence, from \eqref{disjoint}, 
\[
2\le d+h
\le |B|\le2.
\]
Therefore,
\[
d=h=1,\qquad |B|=2,
\]
and
\[
B=x^{-1}(a)\sqcup y^{-1}(a).
\]
This implies that neither
$x$ nor $y$ has a pole in $B$.
Hence, for entire functions $f=x\circ \phi$ and $g=y\circ\phi$, this is impossible since $x$ has a pole on $C$.

Since $\deg x=\deg y=1$, both $x$ and $y$ are
biholomorphic maps from $C$ onto $\PP^1$.
Thus, for the meromorphic functions $f$ and $g$ with $f\not\equiv g$, we have $y=M\circ x$ for
some M\"obius transformation $M\ne\text{id}$. 

Furthermore, since $B=x^{-1}(a)\sqcup y^{-1}(a)$ and neither
coordinate $x,y$ takes values in $A$ on $B$, it follows
from \eqref{support} that $x^{-1}(A)=y^{-1}(A)$.
Hence $M(A)=A$, and $f$ omits both $a$ and $M^{-1}(a)$.
Conversely, any nonconstant meromorphic function $f$
omitting these two values shares $S$ CM with $M\circ f$.
The URSM criterion now follows from Proposition~\ref{lift}.

\section{Optimal unique range sets and consequences}\label{opt}
\begin{proof}[Proof of Theorem~\ref{sharp}]
The lower bounds $\lambda_E\ge 5$ and $\lambda_M\ge 7$ follow from Corollary~\ref{lower}.
For the upper bounds, consider
\[
S_E=\{0,1,2,3,e\}
\quad\text{and}\quad
S_M=\{0,1,2,3,4,6,e\}.
\]
Since $e$ is transcendental, Proposition~\ref{lift}
and Theorem~\ref{marked} imply that $S_E$ is a URSE
and that $S_M$ is a URSM provided that
$A=\{0,1,2,3,4,6\}$ has trivial M\"obius stabilizer.
It remains to show that $A$ has trivial M\"obius stabilizer.

Since M\"obius transformations map generalized circles
to generalized circles, and three distinct points
determine a unique generalized circle, any M\"obius
transformation preserving $A$ also preserves the real
projective line. Hence it induces either a rotation
or a reflection of the cyclically ordered six points. Let $(a_1,\ldots,a_6)=(0,1,2,3,4,6)$ and define the cross ratio
\[
r_i=[a_i,a_{i+1},a_{i+2},a_{i+3}],
\qquad i=1,\ldots,6,
\]
where the indices are taken modulo $6$.
A direct computation gives
\[
(r_1,\ldots,r_6)
=
\left(\frac43,\frac43,\frac32,2,\frac{10}{9},\frac52\right).
\]
Since $M$ preserves or reverses the cyclic order,
it maps four consecutive points to four consecutive
points. Moreover, $M$ preserves cross ratios, and
\[
[u,v,w,t]=[t,w,v,u].
\]
Since $r_3$ and $r_4$ each occur only once in the
above sequence, we must have
$M(B_1)=B_1$ and $M(B_2)=B_2$, where
\[
B_1=\{2,3,4,6\}
\quad\text{and}\quad
B_2=\{3,4,6,0\}.
\]
Hence $M$ also preserves
\[
B_1\setminus B_2=\{2\},\quad
B_2\setminus B_1=\{0\},\quad
A\setminus(B_1\cup B_2)=\{1\}.
\]
Thus $M$ fixes $0,1,2$ and is therefore the identity.
\end{proof}

\subsection{Reduction to special classes of functions}

The study of uniqueness polynomials is closely related
to the geometry of algebraic curves; see, for instance,
\cite{CherryWang,AnWangWong}. In contrast to the
functional equations arising from uniqueness
polynomials, the sharing of a finite set does not
directly yield an algebraic relation between the
functions. Proposition~\ref{lift} allows us to overcome
this difficulty under {\rm (G)} and naturally leads to
the question of whether the study of unique range sets
can be reduced to certain special classes of functions.

Let $\mathcal W$ denote the class of meromorphic
functions consisting of rational functions, elliptic
functions and rational functions of $e^{az}$,
where $a\in\C^*$. The following proposition shows
that, under {\rm (G)}, it suffices to consider
Laurent polynomials in the entire case and functions
in $\mathcal W$ in the meromorphic case.

\begin{proposition}\label{laurent}
Assume {\rm (G)} and let $S\subset\C$ be a finite set
with $|S|\geq5$. Then the following statements hold.
\begin{enumerate}
\item The set $S$ is a URSE if and only if there
exist no distinct nonconstant Laurent polynomials
$L_1,L_2\in\C[t,t^{-1}]$ satisfying
\[
P_S(L_1(t))=ct^jP_S(L_2(t))
\]
for some $c\in\C^*$ and $j\in\mathbb Z$.

\item The set $S$ is a URSM if and only if it is
a unique range set for functions in $\mathcal W$.
\end{enumerate}
\end{proposition}

\begin{proof}
Suppose that two distinct nonconstant meromorphic
functions $f$ and $g$ share $S$ CM.
By Proposition~\ref{lift}, $f$ and $g$ are
algebraically dependent. With the same notation
as in the proof of Theorem~\ref{marked}, we have
\[
g(C)\leq1,\qquad |B|\leq2-2g(C).
\]
Moreover, the zero divisors of $P_S(x)$ and $P_S(y)$
agree on $C\setminus B$.

If $g(C)=1$, then $B=\emptyset$. Composing $x$ and $y$
with the universal covering of $C$ gives two distinct
elliptic functions with a common period lattice
sharing $S$ CM.

If $g(C)=0$, choose a coordinate $t$ on $C$ such that
$B\subseteq\{0,\infty\}$. Then $x(e^z)$ and $y(e^z)$
are distinct rational functions of $e^z$ sharing
$S$ CM. Since the converse is immediate, this proves (2).

If, in addition, $f$ and $g$ are entire, then all
poles of $x$ and $y$ lie in $B$. Hence $g(C)=0$,
and $x$ and $y$ are Laurent polynomials. Since
$P_S(x)/P_S(y)$ has neither zeros nor poles on
$\C^*$, it follows that
\[
P_S(x(t))=ct^jP_S(y(t))
\]
for some $c\in\C^*$ and $j\in\mathbb Z$.
Conversely, substituting $t=e^z$ into such an
identity gives two distinct nonconstant entire
functions $f=L_1(e^z)$ and $g=L_2(e^z)$ satisfying
\[
P_S(f)=ce^{jz}P_S(g).
\]
Since $ce^{jz}$ is nowhere vanishing, $f$ and $g$
share $S$ CM. This proves (1).
\end{proof}

\section{Zariski-generic unique range sets}
\label{sec:zariski}

In this section, we prove Theorems~\ref{generic}
and \ref{exceptional}. The main idea is to show
that, under {\rm (G)} and {\rm (U)}, the exceptional
configurations form constructible subsets of $T_n$
defined over $\Q$.

We first establish a uniform degree bound for
algebraic curves of geometric genus at most one
on the surfaces $X_S$.

\begin{lemma}\label{lem:uniform-degree}
Assume {\rm (U)} and let $n\geq5$. There exists a
positive integer $D=D(n)$ such that every irreducible
algebraic curve $C\subset X_S$ of $g(C)\leq 1$ satisfies
\[
\deg C\leq D
\]
for every $S\in T_n$.
\end{lemma}

\begin{proof}
The surfaces $X_S$ form a smooth projective family
of hypersurfaces of degree $n$ in $\PP^3$ over $T_n$.
By the adjunction formula,
\[
K_{X_S}\cong\OO_{X_S}(n-4).
\]
Since $n\geq5$, every $X_S$ is of general type.

For each irreducible closed subvariety $B\subset T_n$,
applying {\rm (U)} to the restricted family
$\{X_S\}_{S\in B}$ gives a nonempty Zariski-open
subset $U_B\subset B$ and a uniform degree bound $D_B$.

Since $B\setminus U_B$ has finitely many irreducible
components of strictly smaller dimension, repeating
this argument yields finitely many degree bounds
covering $T_n$. Their maximum is the required
constant $D(n)$.
\end{proof}

For each $S\in T_n$, consider the open subsets
\[
W_M=\{[X_0:X_1:X_2:X_3]\in X_S:
(X_0,X_1)\ne(0,0),\ (X_2,X_3)\ne(0,0)\}
\]
and
\[
W_E=\{[X_0:X_1:X_2:X_3]\in X_S:X_1X_3\ne0\}.
\]
The two projections
\[
\pi_1:W_M\to\PP^1,\quad
[X_0:X_1:X_2:X_3]\mapsto[X_0:X_1],
\]
and
\[
\pi_2:W_M\to\PP^1,\quad
[X_0:X_1:X_2:X_3]\mapsto[X_2:X_3]
\]
are regular and take finite values on $W_E$.
Since $F_S(X_0,X_1)=F_S(X_2,X_3)$ on $X_S$,
we obtain
\begin{equation}\label{eq:projection-divisors}
\pi_1^*D_S=\pi_2^*D_S
\quad\text{on }W_M.
\end{equation}

For each $n\geq5$, define
\[
\mathcal B_{E,n}
=\{S\in T_n:S\text{ is not a URSE}\}
\]
and
\[
\mathcal B_{M,n}
=\{S\in T_n:S\text{ is not a URSM}\}.
\]

\begin{lemma}\label{lem:bounded-witnesses}
Assume {\rm (G)} and {\rm (U)}. For $j\in\{E,M\}$,
a configuration $S\in T_n$ belongs to
$\mathcal B_{j,n}$ if and only if there exist
a smooth projective curve $Y$ with $g(Y)\leq1$
and a morphism $\nu:Y\to X_S$ satisfying
\[
1\leq\deg\nu^*\OO_{\PP^3}(1)\leq D(n),
\quad\text{and}\quad
|\nu^{-1}(X_S\setminus W_j)|\leq2-2g(Y),
\]
such that the induced meromorphic functions
$\pi_1\circ\nu$ and $\pi_2\circ\nu$ on $Y$
are nonconstant and distinct.
\end{lemma}

\begin{proof}
Suppose that $S\in\mathcal B_{j,n}$ and let $f,g$
be distinct nonconstant functions of the corresponding
class sharing $S$ CM. As in the proof of
Proposition~\ref{lift}, there exists a nonconstant
holomorphic map
\[
\Phi:\C\longrightarrow W_j\subset X_S
\]
such that $f=\pi_1\circ\Phi$ and $g=\pi_2\circ\Phi$.

By {\rm (G)}, the Zariski closure of $\Phi(\C)$
is an irreducible algebraic curve $C\subset X_S$.
Let $\nu:Y\to C$ be its normalization. Then
$\Phi=\nu\circ\phi$ for some nonconstant holomorphic
map $\phi:\C\to Y$. By uniformization and Picard's theorem,
\[
g(Y)\leq1,\qquad
|Y\setminus\phi(\C)|\leq2-2g(Y).
\]
Since $\Phi(\C)=\nu\circ\phi(\C)\subset W_j$,
\[
\nu^{-1}(X_S\setminus W_j)
\subset Y\setminus\phi(\C).
\]
Hence
\[
|\nu^{-1}(X_S\setminus W_j)|\leq|Y\setminus\phi(\C)|\leq2-2g(Y).
\]
Moreover, since $\nu$ is birational and $g(C)=g(Y)\leq1$,
Lemma~\ref{lem:uniform-degree} yields
\[
1\leq\deg\nu^*\OO_{\PP^3}(1)
=\deg C\leq D(n).
\]
Finally, as $f=\pi_1\circ\nu\circ\phi$ and
$g=\pi_2\circ\nu\circ\phi$ are nonconstant and
distinct, so are $\pi_1\circ\nu$ and $\pi_2\circ\nu$.

Conversely, suppose that such $Y$ and $\nu$ exist.
Let $B=\nu^{-1}(X_S\setminus W_j)$.
By uniformization, the conditions $g(Y)\leq1$
and $|B|\leq2-2g(Y)$ give the existence of a
nonconstant holomorphic map $\phi:\C\to Y\setminus B$.
Composing $\nu\circ\phi:\C\to W_j$ with the two
projections $\pi_i, i=1,2$, we obtain
\[
f=\pi_1\circ\nu\circ\phi,\qquad
g=\pi_2\circ\nu\circ\phi,
\]
which are entire if $j=E$ and meromorphic if $j=M$.
Moreover, $f$ and $g$ are nonconstant and distinct,
and share $S$ CM by \eqref{eq:projection-divisors}.
Hence $S\in\mathcal B_{j,n}$.
\end{proof}

Recall that a subset of $\C^n$ is called
\emph{constructible} if it is a finite union of locally closed subsets
(see \cite[Chapter II, Exercise 3.19]{Hartshorne}).
Equivalently, it is a finite union of sets of the form
\[
\{z\in\C^n:
P_1(z)=\cdots=P_r(z)=0,\ 
Q_1(z)\ne0,\ldots,Q_s(z)\ne0\},
\]
where $P_i,Q_j\in\C[z_1,\ldots,z_n]$.
It is said to be defined over $\Q$ if all these
polynomials can be chosen in $\Q[z_1,\ldots,z_n]$.
\begin{proposition}\label{prop:constructible}
Assume {\rm (G)} and {\rm (U)}. For every $n\geq5$,
both $\mathcal B_{E,n}$ and $\mathcal B_{M,n}$
are constructible subsets of $T_n$ defined over $\Q$.
\end{proposition}
\begin{proof}
Fix $j\in\{E,M\}$. For each $1\leq d\leq D(n)$,
let $\mathcal B_{j,n,d}$ denote the set of
configurations $S\in T_n$ for which there exist
a smooth projective curve $Y$ and a morphism
$\nu:Y\to X_S$ satisfying the conditions of
Lemma~\ref{lem:bounded-witnesses} with
\[
\deg\nu^*\mathcal O_{\mathbb P^3}(1)=d.
\]
By Lemma~\ref{lem:bounded-witnesses},
\[
\mathcal B_{j,n}
=\bigcup_{d=1}^{D(n)}\mathcal B_{j,n,d}.
\]
Since a finite union of constructible sets is
constructible, it suffices to show that each
$\mathcal B_{j,n,d}$ is constructible over $\mathbb Q$.

Let $L=\nu^*\mathcal O_{\mathbb P^3}(1)$.
Such a morphism is given by four sections $u_0,\ldots,u_3$ of $L$
without a common zero, satisfying
\[
 F(u_0,u_1)=F(u_2,u_3),\quad\text{with}\quad
 u_0u_3-u_1u_2\not\equiv0.
\]
Hence, the two projections $$\pi_1\circ\nu([u_0:u_1:u_2:u_3])=[u_0:u_1]$$  and $$\pi_2\circ \nu([u_0:u_1:u_2:u_3])=[u_2:u_3]$$ are distinct.
Moreover, $\pi_1\circ\nu$ is constant if and only if
$bu_0-au_1\equiv0$ for some $[a:b]\in\mathbb P^1$.
Thus, the nonconstancy of the two projections is
equivalent to the linear independence of $u_0,u_1$
and of $u_2,u_3$, respectively.

Now, we consider the following two cases according to the genus of the curve $Y$.

\smallskip
\noindent\emph{Genus zero.} 
Since $g(Y)=0$, we have
\[
|\nu^{-1}(X_S\setminus W_j)|
\leq 2-2g(Y)=2,
\]
after a M\"obius change of coordinates on $Y$,
we may assume that
\[
\nu^{-1}(X_S\setminus W_j)
\subseteq\{0,\infty\},
\]
or equivalently, $\nu(\mathbb C^*)\subseteq W_j$.
 Since $L\simeq\mathcal O_{\mathbb P^1}(d)$, in homogeneous coordinates $[X:Y]$
on $\mathbb P^1$, each section $u_i$ can be
represented by a homogeneous polynomial
\[
u_i(X,Y)=\sum_{k=0}^d a_{ik}X^kY^{d-k},
\quad i=0,1,2,3.
\] 
Comparing coefficients in
\[
\prod_{s\in S}(u_0-su_1)=\prod_{s\in S}(u_2-su_3),\qquad
u_0u_3-u_1u_2\not\equiv0,
\]
gives finitely many polynomial equations and
nonvanishing conditions in $s_1,\ldots,s_n$
and the coefficients $a_{ik}$.
Moreover, the linear independence of $u_0,u_1$
is equivalent to
\[
\operatorname{rank}
\begin{pmatrix}
a_{00}&\cdots&a_{0d}\\
a_{10}&\cdots&a_{1d}
\end{pmatrix}=2,
\]
which amounts to the nonvanishing of at least
one of its $2\times2$ minors.
The same applies to $u_2,u_3$.

It remains to ensure that the four forms have
no common zero on $\mathbb P^1$ and that
$\nu(\mathbb C^*)\subseteq W_j$.
The first condition excludes the existence of
a point $P\in\mathbb P^1$ such that
\[
u_0(P)=u_1(P)=u_2(P)=u_3(P)=0.
\]
The second excludes the existence of
$t\in\mathbb C^*$ such that
\[
\begin{cases}
u_1(t,1)u_3(t,1)=0, & j=E,\\
(u_0(t,1),u_1(t,1))=(0,0)
\ \text{or}\
(u_2(t,1),u_3(t,1))=(0,0), & j=M.
\end{cases}
\]
By Chevalley's theorem (see \cite[Chapter II,
Exercise 3.19]{Hartshorne}), the set of parameters
for which such a point $P$ or $t$ exists is
constructible over $\mathbb Q$. Taking its
complement in the parameter space, we obtain
the constructible set of parameters for which
the four forms have no common zero on
$\mathbb P^1$ and
$\nu(\mathbb C^*)\subseteq W_j$.

\smallskip
\noindent\emph{Genus one.}
Since $g(Y)=1$, we have
\[
|\nu^{-1}(X_S\setminus W_j)|
\leq 2-2g(Y)=0,
\]
and hence $\nu(Y)\subseteq W_j$.
If $j=E$, then both $\pi_1\circ\nu$ and
$\pi_2\circ\nu$ are holomorphic functions on
the compact Riemann surface $Y$, and hence
constant, a contradiction.
It remains to consider the case $j=M$.

We claim that $L\simeq\mathcal O_Y(dO)$ for some
$O\in Y$. Indeed, by Riemann--Roch,
$\dim H^0(Y,L)=d$. Choose a basis $\sigma_1,\ldots,\sigma_d$
and write $\sigma_i=h_i e$ in a local frame $e$ of $L$.
As $g(Y)=1$, we identify $Y$ with $\mathbb C/\Lambda$ for some lattice $\Lambda$, and the
Wronskian
\[
\det\bigl(h_i^{(k)}\bigr)_{
0\leq k\leq d-1,\,1\leq i\leq d}
\,e^{\otimes d}
\]
defines a global holomorphic section of
$L^{\otimes d}$. Since $\deg L^{\otimes d}=d^2>0$,
this section vanishes at some point $O\in Y$.
Consequently, a nontrivial linear combination
of $\sigma_1,\ldots,\sigma_d$ vanishes to order at least
$d$ at $O$. Since $\deg L=d$, its zero divisor
is precisely $d[O]$, proving the claim.

We now write $Y$ in the Weierstrass form
\[
y^2=4x^3-g_2x-g_3,\qquad
g_2^3-27g_3^2\ne0,
\]
with $O$ at infinity. Recall that
$H^0(Y,\mathcal O_Y(dO))$ can be identified
with the space of meromorphic functions on $Y$
whose only possible pole is at $O$, of order
at most $d$.
Since $x$ and $y$ have poles only at $O$,
of orders two and three, respectively, we have
\[
\ord_O(x^k)=-2k,\qquad
\ord_O(x^ky)=-(2k+3).
\]
Consequently, the monomials
\[
\{x^k:k\geq0,\ 2k\leq d\}
\cup
\{x^ky:k\geq0,\ 2k+3\leq d\}
\]
are linearly independent, since they have
distinct pole orders. There are precisely $d$
such monomials, and hence they form a basis
of $H^0(Y,\mathcal O_Y(dO))$ by Riemann--Roch.
Thus, each section $u_i$ can be written as
\[
u_i=A_i(x)+yB_i(x),\qquad i=0,1,2,3,
\]
where
\[
A_i(x)=\sum_{0\leq 2k\leq d}a_{ik}x^k,
\qquad
B_i(x)=\sum_{\substack{3\le 2k+3\leq d}}
b_{ik}x^k.
\]

By the Weierstrass form,  every polynomial in $x$ and $y$ can be
expressed on $Y$ in the form $A(x)+yB(x)$,
where $A,B\in\mathbb C[x]$.
Thus, we may write
\[
F(u_0,u_1)-F(u_2,u_3)=A(x)+yB(x),
\]
where the coefficients of $A$ and $B$ are
polynomials with rational coefficients in
the parameters
$s_1,\ldots,s_n,g_2,g_3,a_{ik},b_{ik}$.
Since $1$ and $y$ are linearly independent
over $\mathbb C(x)$, $F(u_0, u_1)\equiv F(u_2, u_3)$ if and only if
$A\equiv B\equiv0$.
The same argument applies to the nonvanishing
condition $u_0u_3-u_1u_2\not\equiv0$.
The linear independence conditions can again
be expressed in terms of the minors of the
coefficient matrices.

Finally, by the definition of $W_M$, the
condition $\nu(Y)\subseteq W_M$ is equivalent
to requiring that neither $(u_0,u_1)$ nor
$(u_2,u_3)$ have a common zero on $Y$.
On the affine part $Y\setminus\{O\}$,
this is a constructible condition over
$\mathbb Q$ by the same projection argument
as in the genus zero case.

At $O$, a section of $\mathcal O_Y(dO)$
is nonzero precisely when its representing
meromorphic function has a pole of order
exactly $d$. Thus, in each pair, at least
one of the coefficients corresponding to
the basis monomial of pole order $d$ must
be nonzero. If $d=1$, no admissible morphism
exists, since $\dim H^0(Y,L)=1$.

This completes the proof that all the required
conditions are constructible over $\mathbb Q$.
\end{proof}

\begin{proof}[Proof of Theorem~\ref{exceptional}]
Fix $n\geq5$ and a set
$A=\{s_1,\ldots,s_{n-1}\}\subset\C$.
For $j\in\{E,M\}$, define
\[
S_j(A)=
\{a\in\C\setminus A:
(s_1,\ldots,s_{n-1},a)\in\mathcal B_{j,n}\}.
\]
By Proposition~\ref{prop:constructible},
$S_j(A)$ is a constructible subset of $\C$
defined over $\Q(A)$.

By Proposition~\ref{lift} and Theorem~\ref{marked},
$S_E(A)$ contains no point transcendental over
$\Q(A)$. The same holds for $S_M(A)$ whenever
$n\geq7$ and $\Aut(A)$ is trivial.
Since a constructible subset of $\C$ is either
finite or cofinite, these exceptional sets are finite.

We now establish a uniform bound for their
cardinalities. For fixed $n$ and $j\in\{E,M\}$,
write
\[
\mathcal B_{j,n}=\bigcup_{\nu=1}^{r}V_\nu,
\]
where each $V_\nu$ is defined by finitely many
conditions of the form $P=0$ or $Q\ne0$, with
$P,Q\in\Q[X_1,\ldots,X_n]$.
Let $d$ be a positive integer bounding the degrees
of all these polynomials.

After fixing $s_1,\ldots,s_{n-1}$, consider
\[
V_\nu(A)=
\{a\in\C\setminus A:
(s_1,\ldots,s_{n-1},a)\in V_\nu\}.
\]
Then
\[
S_j(A)=\bigcup_{\nu=1}^{r}V_\nu(A).
\]
If $S_j(A)$ is finite, each nonempty $V_\nu(A)$
must satisfy at least one nonzero polynomial
equation in $a$. Otherwise, $V_\nu(A)$ would be
cofinite in $\C$.
Since fixing the first $n-1$ variables does not
increase the degree of a polynomial, we obtain
\[
|V_\nu(A)|\leq d,
\]
and hence
\[
|S_j(A)|\leq rd.
\]
Taking the maximum of these bounds for $j=E,M$,
we obtain a positive integer $N(n)$ depending
only on $n$ such that
\[
|S_j(A)|\leq N(n)
\]
whenever $S_j(A)$ is finite.

Moreover, if $S_j(A)$ is finite, then every
$a\in S_j(A)$ is a zero of some nonzero
polynomial $P\in\Q(A)[t]$ of degree at most $d$.
Consequently,
\[
[\Q(A,a):\Q(A)]\leq\deg P\leq d\leq N(n).
\]

Finally, suppose that $\Aut(A)$ is nontrivial.
Choose a nonidentity $M\in\Aut(A)$.
For every $a\notin A$, there exists a nonconstant
meromorphic function $f$ omitting both $a$ and
$M^{-1}(a)$. Then $f$ and $M\circ f$ are distinct
and share $A\cup\{a\}$ CM.
Thus $A\cup\{a\}$ is not a URSM.
\end{proof}
\appendix
\section{Some auxiliary results}

For the convenience of the reader, we collect
some basic facts concerning projective surfaces,
algebraic curves and M\"obius transformations
used in the preceding sections.
\subsection{Basic geometric facts}

\begin{lemma}\label{lem:smooth}
Let $S\subset\C$ be a nonempty finite set and put
\[
F(U,V)=\prod_{s\in S}(U-sV).
\]
Then the surface $X_S\subset\PP^3$ defined by
\[
F(X_0,X_1)-F(X_2,X_3)=0
\]
is smooth and irreducible.
\end{lemma}

\begin{proof}
Since $F$ is square-free, Euler's identity
\[
UF_U+VF_V=|S|F
\]
implies that
\[
F_U(U,V)=F_V(U,V)=0
\quad\Longrightarrow\quad
(U,V)=(0,0).
\]
Indeed, otherwise $F$ would have a multiple
zero in $\PP^1$.

Let
\[
G=F(X_0,X_1)-F(X_2,X_3).
\]
If all four partial derivatives $G_{X_0}, G_{X_1}, G_{X_2}, G_{X_3}$ of $G$ vanished
at a point of $X_S$, the preceding observation
would give
\[
X_0=X_1=X_2=X_3=0,
\]
which is impossible in $\PP^3$.
Thus $X_S$ is smooth.

If $G=G_1G_2$ for two nonconstant homogeneous
polynomials, then their zero loci intersect in
$\PP^3$ by the projective dimension theorem.
At every point of their intersection, all partial
derivatives of $G$ vanish, contradicting the
smoothness of $X_S$.
Hence $X_S$ is irreducible.
\end{proof}

\begin{lemma}\label{lem:uniformization}
Let $C$ be an irreducible projective algebraic curve
and let $\Phi:\C\to C$ be a nonconstant holomorphic
map. Denote by $\nu:Y\to C$ the normalization of $C$.
Then $\Phi$ lifts to a holomorphic map
$\phi:\C\to Y$. Moreover, if
\[
B=Y\setminus\phi(\C),
\]
then
\[
g(Y)\leq1,\qquad |B|\leq2-2g(Y).
\]
Conversely, if $Y$ is a smooth projective curve
of genus at most one and $B\subset Y$ satisfies
$|B|\leq2-2g(Y)$, then there exists a nonconstant
holomorphic map $\C\to Y\setminus B$.
\end{lemma}

\begin{proof}
The existence of the lift follows from the
universal property of normalization.
By the uniformization theorem, there is no
nonconstant holomorphic map from $\C$ into
a hyperbolic Riemann surface. Consequently,
$g(Y)\leq1$.

If $g(Y)=1$, the omission of any point would
make the target hyperbolic. If $g(Y)=0$,
Picard's theorem implies that at most two
points can be omitted.

Conversely, if $g(Y)=1$, then $B=\varnothing$
and the universal covering gives the required map.
If $g(Y)=0$, choose a coordinate on $Y$ such that
$B\subseteq\{0,\infty\}$ and use the exponential map.
\end{proof}

\begin{lemma}\label{lem:mobius}
Let $K\subset\C$ be a subfield and let
$M\in\operatorname{PGL}_2(\C)$.
Suppose that $M$ sends three distinct points of
$\PP^1(K)$ into $\PP^1(K)$. Then
$M\in\operatorname{PGL}_2(K)$.
Furthermore, if $M$ fixes a point transcendental
over $K$, then $M$ is the identity.
\end{lemma}

\begin{proof}
Since any three distinct points of $\PP^1(K)$
can be mapped to $0,1,\infty$ by a M\"obius
transformation defined over $K$, the first
assertion follows from the uniqueness of a
M\"obius transformation determined by the
images of three distinct points.

Define
\[
M(z)=\frac{\alpha z+\beta}{\gamma z+\delta},
\qquad
\alpha,\beta,\gamma,\delta\in K.
\]
If $M(a)=a$, then
\[
\gamma a^2+(\delta-\alpha)a-\beta=0.
\]
Since $a$ is transcendental over $K$, it follows
that $\gamma=\beta=0$ and $\delta=\alpha$.
Thus $M$ is the identity.
\end{proof}

\end{document}